\documentclass[12pt]{amsart}

\newcounter{defcounter}
\usepackage{enumitem,latexsym,amsthm}
\usepackage{amssymb,latexsym,eufrak,amsmath,amscd,graphicx}
\usepackage[all]{xy}
\usepackage{comment}
\usepackage{pdfsync}

\numberwithin{equation}{section}

\theoremstyle{plain}
\newtheorem{theorem}{Theorem}
\newtheorem{proposition}[theorem]{Proposition}

\newtheorem{lemma}[theorem]{Lemma}

\newtheorem{proposition.definition}[theorem]{Proposition/Definition}

\newtheorem{theoremalpha}{Theorem}
\newtheorem{corollaryalpha}[theoremalpha]{Corollary}
\newtheorem{propositionalpha}[theoremalpha]{Proposition}

\theoremstyle{definition}

\newtheorem{remark}[theorem]{Remark}
\newtheorem{example}[theorem]{Example}

\newcommand{\lra}{\longrightarrow}

\newcommand{\noi}{\noindent}
\newcommand{\PP}{\mathbf{P}}

\newcommand{\ZZ}{\mathbf{Z}}
\newcommand{\CC}{\mathbf{C}}
\newcommand{\QQ}{\mathbf{Q}}

\newcommand{\OO}{\mathcal{O}}

\newcommand{\II}{\mathcal{I}}

\newcommand{\HH}[3]{H^{{#1}} \big( {#2} , {#3} \big)}

\newcommand{\hh}[3]{h^{{#1}} \big( {#2} , {#3} \big)}

\newcommand{\Pic}{\textnormal{Pic}}

\newcommand{\dra}{\dashrightarrow}

\newcommand{\ol}[1]{\overline{#1}}

\numberwithin{theorem}{section}
\numberwithin{equation}{section}

\newcounter{parasection}[section]

\begin{document}

\title{Surfaces without normal models in $\PP^3$}

\author{Nathan Chen}
\address{Instituto de Matemática Pura e Aplicada (IMPA)}
\email{nathan.chen@impa.br}

\author{Robert Lazarsfeld}
\address{Stony Brook University and University of Pennsylvania}
\email{robert.lazarsfeld@stonybrook.edu}

\author{Federico Moretti}
\address{Stony Brook University}
\email{federico.moretti@stonybrook.edu}

\begin{abstract} A folk question asks whether every complex projective surface is birational to a surface $S \subseteq \PP^3$ having only isolated singularities. We construct examples where no such model exists. Along the way we prove a result of independent interest about mappings between smooth plane curves. \end{abstract}

\maketitle

\setlength{\parskip}{.13in minus .03in}

\section*{Introduction}

\renewcommand{\theequation}{\arabic{equation}}
\setcounter{equation}{0}

The purpose of this note is to exhibit some   smooth   surfaces that do not admit birational models as normal surfaces in $\PP^3$.

Let $X$ be a smooth complex projective surface. It is classical that $X$ can be realized birationally as a hypersurface  $S \subset  \PP^3$, but the usual construction via generic projection  produces surfaces $S$ that are typically singular along a curve. A folk problem asks whether one can find $S$ having only isolated singularities (cf.~\cite{Pol}, \cite[Problem 10]{CDFP}, \cite[Problem 1.6]{AimPL}). There are several interesting constructions  \cite{Tok, ACL,CLM}, but to the best of our knowledge no examples   have emerged up to now of smooth surfaces that are provably not birational to normal surfaces in $\PP^3$.

As a number of authors observe
(cf.~\cite{CDFP}, \cite{AimPL}, \cite{MO}, \cite[Question~6.6]{Voi}),
the presence of plane curves yields a natural obstruction to the existence of normal models.  Namely, suppose that $S  \subseteq \PP^3$ is a surface with only isolated singularities. Then a general hyperplane section of $S$ is a smooth plane curve. Consequently any surface $X$ birationally isomorphic to $S$ must be covered  by birational images of such curves,  and any three general points of $X$ lie on one of them. The issue is to find a mechanism to rule this out. 

The following result was shown to us  by ChatGPT:
\begin{theoremalpha} \label{ChatGPT.Thm}
Let $C_d, B_e$ be smooth plane curves of degrees $d, e \ge 3$, and let
\[  f : C_d \lra B_e \]
be a branched covering of degree $n$. Then
\[    n \ \ge \ \left ( \frac{d}{e} \right)^2. \]
\end{theoremalpha}
\noi Note that the inequality is best possible: there exist branched coverings $g: \PP^2 \lra \PP^2$ of any square degree $n = k^2$, and the preimage of a curve $B_e \subseteq \PP^2$ transverse to $g$ gives an example with $d = ke$. In fact, we  show (Proposition \ref{prop:equality}) that if $e \ge 4$ then any boundary example is of this type. The case $e = 3$ of the Theorem follows from a result of Smith and Vogt \cite[Theorem 2.9]{SV}, and this seems to have been one of the antecedents that led Chat to the statement. 

Now fix a smooth plane curve $B_e \subseteq \PP^2$ of degree $e \ge 3$, and take a double covering $D \to B_e$ that is sufficiently ramified so that 
\[ 2g(D) - 2 \, \ge  \,2e^2.   \]
We claim that   $D$ cannot be covered by any smooth plane curve. In fact, suppose to the contrary that $C_d \to D$ is a covering of degree $\nu$ by a smooth plane curve of degree $d$. Applying Riemann--Hurwitz to this map, and the Theorem to the composition $C_d \to D \to B_e$, we find:\[
\begin{aligned}
2\nu e^2
 &\leq \ \nu(2g(D)-2)\\
&\leq \ 2g(C_d)-2\\
&< \ d^2\\
&\leq \ 2\nu e^2,
\end{aligned}
\]
a contradiction. 
Therefore:
\begin{corollaryalpha} \label{CorIntro}
Let $X$ be any smooth projective surface that dominates $D$, for example $X = D \times \Gamma$ for a curve $\Gamma$. Then $X$ is not birational to a normal surface in $\PP^3$.
\end{corollaryalpha}
\noi  Furthermore, $D \times D$ contains no curve birational to a smooth plane curve, thus answering
the stronger question raised in \cite[Problem 10]{CDFP}. Observe  that when $e = 3$, the result of Smith--Vogt is all that we need here.

A slightly different argument yields other examples. For instance, we prove:
\begin{propositionalpha} \label{PropositionC.Intro}
Let $X \subseteq \PP^9$ be a smooth complete intersection of seven quadrics. Then $X$ does not admit a normal model in $\PP^3$.
\end{propositionalpha} 
 \noi Note that  in contrast to the examples in Corollary \ref{CorIntro}, these surfaces are regular and a very general one has  $\Pic = \ZZ$. 
  
 Theorem \ref{ChatGPT.Thm}, which seems to us of independent interest,  occupies  \S \ref{Section1}. Starting with a covering $C \lra B$,
the idea is to use the pull-back of $\OO_B(1)$  to build a rank three bundle on the plane containing $C$. If the asserted inequality fails,  this bundle turns out to produce an extension of the covering to a rational mapping of the planes defined by polynomials of too small degree.
Section \ref{Sect2} is devoted to further examples, including the proof of Proposition \ref{PropositionC.Intro}.

\subsection*{Acknowledgements and AI Use}  Over the years we have had enjoyable conversations about these questions with a number of colleagues, including Fabrizio Catanese, Joe Harris, Mihnea Popa, John Ottem and Claire Voisin. As indicated above, the main ideas and results of the present note originate with ChatGPT, and we have also consulted Claude under the Claude for Science program.\footnote{From early 2026 through October of that year, we  used AI on a number of occasions  without success to  search for varieties not covered by birational models of smooth plane curves. In November we put the problem to the newly released ChatGPT Astra 6.2, and it immediately came up with the approach discussed here. We were surprised by how simple and classical the idea turned out to be.} The proof we give of Theorem \ref{ChatGPT.Thm} is not
the one that Chat originally proposed: it involves a  vector bundle argument that we developed
and refined in subsequent discussions with Chat, with a simplification suggested by Claude. Chat also provided helpful input concerning the exposition. Of course the authors take full responsibility for the correctness of this note.

%%%%%%%%%%%%%%%%%%%%%%%%%
%.  SECTION 1
%%%%%%%%%%%%%%%%%%%%%%%%%%%%

\numberwithin{equation}{section} 

\section{Proof of Theorem \ref{ChatGPT.Thm}} \label{Section1}

This section is devoted to the proof of Theorem \ref{ChatGPT.Thm} from the Introduction.

We start with a more or less standard observation about pencils on smooth plane curves.
(Compare \cite{CK}, \cite[Exercise 4.12]{LLS}, \cite[Proposition~2.5]{SV}.)

\begin{lemma}\label{prop:pencil}
Let $C \subseteq  \PP^2$ be a smooth plane curve of
degree $d$, and let $\alpha$ be a line bundle of degree $m$ on
$C$ generated by a pencil $W\subseteq \HH{0}{C}{\alpha}$. Assume that  \[ m \ < \  d^2/4. \] Then there
exists an integer $t$ with
\begin{equation} \label{Lemma.1.1.Equation}
0 \, < \; t \; < \;   d/2 \quad , \qquad
t(d-t) \; \leq \; m,
\end{equation}
and a complete intersection $Z  \subseteq \PP^2$ of type $(t,t)$
such that the given pencil on $C$ is cut out by  $($the moving part of\,$)$ the pencil
of curves of degree $t$ on $\PP^2$ passing through $Z $.
\end{lemma}

\begin{proof}
View $\alpha$ as a sheaf on $\PP = \PP^2$ via extension by zero. The exact sequence $$
0 \longrightarrow F \longrightarrow W \otimes \mathcal O_\PP \longrightarrow \alpha \longrightarrow 0
$$
defines a rank two vector bundle $F$ on $\PP$. 
Since $c_1(F) = -d$ and $c_2(F) = m < d^2/4$, Bogomolov
instability gives an exact sequence
$$
0 \longrightarrow \mathcal O_\PP(-t) \longrightarrow F
\longrightarrow \mathcal I_{Z_0}(t-d) \longrightarrow 0,
$$
where $Z_0$ is a finite subscheme and $t < d/2$.
Since $H^0(F) = 0$ we see that $t >0$, and comparing second Chern classes gives
$$
m \; = \; t(d-t) + \operatorname{length}(Z_0) \; \geq \; t(d-t).
$$
Consider now the composition
$$
\mathcal O_\PP(-t) \hookrightarrow F
\hookrightarrow W \otimes \mathcal O_\PP.
$$
It is saturated away from $C$, and hence everywhere since $t < d$.
Its cokernel is therefore of the form $\mathcal I_{Z}(t)$,
where $Z $ is a complete intersection of type $(t,t)$.
The resulting surjection
$$
\mathcal I_{Z}(t) \longrightarrow \alpha
$$
identifies $\alpha$ with $\mathcal O_C(t)(-(Z \cap C))$
and $W$ with $\HH{0}{\PP}{\mathcal I_{Z}(t)}$. The Lemma follows.\end{proof}

\begin{remark}
It will be useful to have at hand a numerical consequence of the Lemma. Specifically, suppose that 
\[
m \ < \ \frac{e-1}{e^2} d^2 
\]
for some integer $e \ge 2$. Then
\begin{equation} \label{d/e.Ineq}
t \ < \ \frac{d}{e}.
\end{equation}
In fact, $\frac{e-1}{e^2}d^2 = \frac{d}{e} \left ( d - \frac{d}{e} \right)$ and the function $x \mapsto x(d-x)$ is strictly increasing on $[0, \frac{d}{2}]$. So the assertion follows from   \eqref{Lemma.1.1.Equation}. \end{remark}

We now turn to the proof of the Theorem.

\begin{proof} [Proof of Theorem \ref{ChatGPT.Thm}]
We start by establishing some notation. Let $B = B_e$ and $C = C_d$ be smooth plane curves of degrees $e \ge 3$ and $d$ respectively, and denote by $\QQ$ and $\PP$  the copies of $\PP^2$ in which these curves are embedded:
\[
B \ \subseteq \ \QQ \, = \PP^2 \ \ \ , \ \ \ C \ \subseteq \ \PP \, = \, \PP^2. 
\]
We suppose given a branched covering $f : C \lra B$ of degree $n$, and aiming for a contradiction we assume
\begin{equation} \label{Degree.too.Small.Eqn}
 n \ < \ \left ( \frac{d}{e} \right)^2.
\end{equation}
The plan is to show that under this assumption  $f$ extends
to a rational mapping $\PP \dra \QQ$ defined by
polynomials of degree $k < d/e$, which would give an equation of degree $ke < d$ vanishing on $C$. 

Let $\beta = \OO_B(1)$ and put
\[ V \ = \  \HH{0}{B}{ \beta}  \ = \ \HH{0}{\QQ}{\OO_\QQ(1)},\] so that $\QQ = \PP(V)$. 
Set 
\[ \alpha \ =\  f^* \beta.  \] This is a line bundle of degree $en$ on $C$, which is generated by (the pull-back to $C$ of the sections in) $V$. As in the proof of Lemma \ref{prop:pencil} we view $\alpha$ as a sheaf on $\PP$ and define a rank three bundle $F$   via the exact sequence
\[
0 \lra F \lra V \otimes_\CC \OO_{\PP} \lra \alpha \lra 0.
\]
The invariants of $F$ are
\[ c_1(F) \ = \ -d \ \ , \ \ c_2(F) \ = \ ne. \]

Now fix a point $p \in B$, and consider the pencil
\[
V_p \ = \ \HH{0}{B}{\beta(-p)} \ \subseteq \ V
\]
given by lines in $\QQ$ through $p$. Pulling back,
we obtain a pencil of degree $(e-1)n$ on $C$ generating the
line bundle
\[
\alpha_p \ = _{\text{def}} \ f^*(\beta(-p)) \ \subseteq \ \alpha.
\]
Let $F_p$ be the rank two vector bundle on $\PP$ defined
by $V_p$:
\[
0 \lra F_p \lra V_p \otimes_\CC \OO_\PP
\lra \alpha_p \lra 0.
\]
The inclusions $V_p \subseteq V$ and
$\alpha_p \subseteq \alpha$ determine an embedding  of sheaves
$F_p \subseteq F$.

Thanks to \eqref{Degree.too.Small.Eqn}, we have
\begin{equation} \label{alphap.Eqn}
\deg \alpha_p \ = \ (e-1)n
\ < \ \frac{e-1}{e^2}d^2
\ < \ \frac{d^2}{4}.
\end{equation}
The argument in the proof of
Lemma~\ref{prop:pencil}  consequently applies to $F_p$, giving rise to an integer $t_p$ and an inclusion
\[
\OO_\PP(-t_p) \ \subseteq \ F_p \ \subseteq \ F. 
\]
In view of \eqref{alphap.Eqn},  it follows from   \eqref{d/e.Ineq} that
\begin{equation} \label{tp.Estimate}
0 \ < \ t_p \ < \ \frac{d}{e} \ \leq \ \frac{d}{3}.
\end{equation}
(We   only need to consider  general points $p \in B$, in which case all the integers $t_p$ coincide. However we retain the subscript  to remind ourselves that $\OO_{\PP}(-t_p)$ is a subsheaf of $F_p$.)

Let $U \subseteq F$ be the saturated subsheaf spanned by
the $\OO_\PP(-t_p)$ as $p$ varies over $B$. We claim that
$U$ has rank two. In fact, given any three points
$p,q,r \in B$, the determinant of the mapping
\[
\OO_\PP(-t_p) \oplus \OO_\PP(-t_q) \oplus
\OO_\PP(-t_r) \lra F
\]
is a section of $\OO_\PP(t_p+t_q+t_r-d)$, and hence
vanishes thanks to \eqref{tp.Estimate}. Thus $U$ has
rank at most two. On the other hand, if $U$ had rank
one, then $U$ and $\OO_\PP(-t_p)$ would coincide
generically for every $p$, and hence
\[
U \ \subseteq \ V_p \otimes_\CC \OO_\PP
\]
for every $p \in B$. But this is impossible since
$\bigcap_{p \in B} V_p = 0$. Note that upon choosing generic $p, q \in B$, we find that
\[
c_1(U) \ \geq \ -t_p-t_q \ > \ -2d/3.
\]

We claim next that $U$ is saturated in
$V \otimes_\CC \OO_\PP$. In fact, if $\ol{U}$ denotes
its saturation, then the torsion sheaf $\ol{U}/U$
embeds in $\alpha$ since $F/U$ is torsion-free.
Since any non-zero subsheaf of \(\alpha\) has first Chern class \(d\), if this quotient were non-zero  we would get
\[
c_1(\ol{U}) \ = \ c_1(U) + d
\ > \ -2d/3 + d \ > \ 0,
\]
which is impossible since $\ol{U}$ sits inside a trivial bundle. We therefore arrive at an exact sequence
\[
0 \lra U \lra V \otimes_\CC \OO_\PP
\lra \II_T(k) \lra 0 \tag{*}
\]
for some finite subscheme $T \subseteq \PP$ and some
integer $k$.  The quotient on the right  defines a rational mapping
\[ g :  \PP \dra \QQ \, = \, \PP(V) \] given by homogeneous polynomials of degree $k$. On the other hand, there is a natural surjection
\[
\II_T(k) \lra \alpha,
\]
and it follows that $g$ coincides with $f$ on $C$, i.e. $g$ extends $f$. Observe that $g$ is dominant, since $\PP$ cannot map onto $B$. 

We next show that $k \le t_p$ for general $p \in B$. In fact, choose $p$ that is not the image of a curve contracted by $g$.  The composition
\[
V_p \otimes_\CC \OO_\PP \lra \II_T(k)
\hookrightarrow \OO_\PP(k) \tag{**}
\]
is then given by two polynomials of degree $k$ having
no common factor, and hence its kernel is
$\OO_\PP(-k)$. But $\OO_\PP(-t_p)$ lies in the intersection $U \cap (V_p \otimes_\CC \OO_\PP)$, and hence is also in the kernel of (**).  Thus we have
an inclusion
\[
\OO_\PP(-t_p) \hookrightarrow \OO_\PP(-k),\]
and the assertion follows. Thanks to \eqref{tp.Estimate}, this in turn implies that
$
k  < d/e.
$

But now consider the pull-back under $g$ of the equation defining $B \subseteq \QQ$. This is a non-zero homogeneous polynomial of degree $ke$ vanishing on $C$. Since
$d > ke$, this is impossible, and we have arrived at the
required contradiction.
\end{proof}

Although this is not needed in the sequel, the argument just completed also allows us to 
characterize equality in Theorem \ref{ChatGPT.Thm}
when $e \geq 4$.

\begin{proposition}\label{prop:equality} 
In the setting of Theorem \ref{ChatGPT.Thm}, assume that
$e \geq 4$ and that
\[
n \ = \ \left(\frac{d}{e}\right)^2.
\]
Then $d = ke$ for some positive integer $k$, and $f$ extends uniquely to a morphism
\[
g : \PP \lra \QQ
\]
defined by homogeneous polynomials of degree $k$. Moreover, $C = g^{-1}(B)$ $($scheme-theoretically$)$.
\end{proposition}

\begin{proof}
We follow the proof of Theorem \ref{ChatGPT.Thm},
indicating the changes that arise in the present situation.
Since
\[
\deg \alpha_p \ = \ (e-1)n
\ = \ \frac{e-1}{e^2}d^2
\ < \ \frac{d^2}{4},
\]
we can again apply Lemma \ref{prop:pencil} to the pencil
$V_p$ generating $\alpha_p$. The numerical argument
leading to \eqref{d/e.Ineq} now gives
\[
0 \ < \ t_p \ \leq \ \frac{d}{e} \ < \ \frac{d}{3},
\]
the last inequality thanks to the hypothesis that $e \geq 4$.
The argument constructing the rank two subsheaf
$U \subseteq F$ therefore goes through unchanged,
giving rise to a dominant rational mapping
$g : \PP \dra \QQ$ extending $f$ and defined by
polynomials of degree $k \leq t_p$.

Pulling back under $g$ the equation defining $B$, we see
as before that $ke \geq d$. Thus
\[
\frac{d}{e} \ \leq \ k \ \leq \ t_p \ \leq \ \frac{d}{e},
\]
and hence $d = ke$, so that $n = k^2$.
In particular, the pull-back under $g$ of the equation
defining $B$ is a non-zero scalar multiple of the equation
defining $C$. If the polynomials defining $g$ had a common
zero, the equation of $C$ would vanish there to order at
least $e$, contradicting the smoothness of $C$.
Therefore $g$ is a morphism, and
$C = g^{-1}(B)$ scheme-theoretically.

Finally, to see uniqueness, observe that any morphism
$g' : \PP \lra \QQ$ extending $f$ necessarily satisfies
\[
(g')^*\OO_\QQ(1) \ = \ \OO_\PP(k)
\]
(compare degrees on $C$). Since $k < d$, the restriction
mapping
\[
\HH{0}{\PP}{\OO_\PP(k)} \lra \HH{0}{C}{\OO_C(k)}
\]
is injective. Hence $f$ determines the polynomials
defining $g$ up to a common scalar.
\end{proof}
\begin{remark}
The hypothesis $e \geq 4$ is necessary: translation by a general point on a smooth plane cubic does not
extend to an automorphism of the plane.
\end{remark}

\begin{example}
There exist coverings of degree close to the lower bound
in Theorem \ref{ChatGPT.Thm} that do not extend to morphisms
of the ambient planes. In fact, fix $e \geq 4$, put $d = e(e-1)$, and consider the smooth plane curves given by
\[
\begin{aligned}
B \, &: \quad v^e \ = \ u^e - uw^{e-1} \ &\subseteq \ \ \PP^2_{u,v,w}, \\
C \, &: \quad y^d \ = \ x^d - z^d  \ &\subseteq \ \ \PP^2_{x,y,z}.
\end{aligned}
\]
The rational mapping
\[
[x:y:z] \ \mapsto \ [x^e:xy^{e-1}:z^e]
\]
restricts to a covering $f : C \lra B$ of degree $n = e(e-1)$. However this mapping has a point of indeterminacy at
$[0:1:0]$ (which lies off $C$). Any extension of $f$
to a morphism of the planes would necessarily be defined by polynomials of degree $e$ (compare degrees on $C$), and hence by the uniqueness argument in the previous proof would coincide with this mapping. Note that
\[
\frac{n}{(d/e)^2} \ = \ \frac{e}{e-1}
\ \longrightarrow \ 1
\qquad \text{as } e \to \infty.
\]
\end{example}

\begin{remark}
 Harui, Komeda and Ohbuchi \cite{HKO} classify double coverings between smooth plane curves. In the notation of Theorem \ref{ChatGPT.Thm}, they show that if $n=2$, then necessarily $e=3$ and
$d=3$ or $4$.
\end{remark}

\begin{remark}
The arguments of this section are related to work of
Serrano, Reider and Paoletti \cite{Ser, Rei, Pao} on
the problem of extending morphisms defined on a divisor
in a projective variety. In particular, in studying
morphisms to curves, Paoletti also makes use of the
pencils arising from projection from varying points
of a plane model of the target curve.
\end{remark}

\section{Additional examples} \label{Sect2}

We start by noting a variant of Corollary \ref{CorIntro} from the Introduction. Namely, suppose that
\[
X \ = \ B_e \, \times \, B_h
\]
is the product of two smooth plane curves of degrees $e, h$. If 
\[
\frac{1}{e} \, + \, \frac{1}{h} \ \le \ \frac{1}{3},
\]
then $X$ does not admit a normal model $S_d \subseteq \PP^3$. 
In fact, a general plane section $C_d$ of such a model
would give rise to a morphism $f : C_d \lra X$ with
\[
\deg f^*\OO_X(K_X) \ \leq \ d(d-4)
\]
(consider the determinant of the differential of the birational
mapping $S_d \dra X$ along $C_d$).
In particular, $d \geq 5$.
On the other hand, denoting by $n_e$ and $n_h$ the
degrees of the induced coverings of $B_e$ and $B_h$
by $C_d$, we find thanks to Theorem \ref{ChatGPT.Thm} that
\[
\begin{aligned}
\deg f^*\OO_X(K_X)
& \ = \ n_e e(e-3) + n_h h(h-3) \\
& \ \geq \ d^2 \left( 2 - \frac{3}{e} - \frac{3}{h} \right) \\
& \ \geq \ d^2,
\end{aligned}
\]
a contradiction.

We next turn to a slightly different source of examples. Specifically, we prove:
\enlargethispage{\baselineskip}
\begin{proposition}\label{Prop.Additional.Examples}
Let $X \subseteq \PP^N$ be a smooth surface defined set-theoretically by equations of degrees $\leq b$, where $b \geq 2$, and denote by $H$ the hyperplane
class on $X$. If
\begin{equation} \label{KX.Bound}
K_X - \frac{b^2}{b-1} \cdot H
\quad \text{is nef},
\end{equation}
then $X$ does not admit a normal model in $\PP^3$.
\end{proposition}
 \noi  \noi This implies Proposition \ref{PropositionC.Intro}
in the Introduction: by adjunction, the divisor appearing
in \eqref{KX.Bound} is trivial in this case. Note that the hypothesis implies that $K_X$ is ample, and in particular $X$ is of general type.

\begin{proof}
We begin by noting a consequence of Lemma \ref{prop:pencil}.
Suppose that $C \subseteq \PP = \PP^2$ is a smooth plane
curve of degree $d$, and that $u : C \lra \PP^N$ is
a non-constant morphism with
\[
\deg u^*\OO_{\PP^N}(1) \ < \ \frac{b-1}{b^2}d^2.
\]
Then $u$ extends to a rational mapping
$\PP \dra \PP^N$ given by polynomials of degree
$t < d/b$.
In fact, choosing a pencil generating the line bundle
$\alpha = u^*\OO_{\PP^N}(1)$, Lemma \ref{prop:pencil}
and the inequality \eqref{d/e.Ineq}
(with $b$ in place of $e$) give an inclusion
\[
\alpha \ \subseteq \ \OO_C(t)
\quad \text{with } t < d/b.
\]
The sections of $\alpha$ defining $u$ can therefore
be viewed as sections of $\OO_C(t)$, which in turn
lift to sections of $\OO_\PP(t)$. The lifted sections
define the required rational mapping.

Suppose  that there exists a normal surface
$S = S_d  \subseteq   \PP^3 $
 of degree $d$ admitting a
birational mapping 
\[ \phi\, : \, S \dra X. \] Observe that $d \ge 5$ since $X$ is of general type. Let
\[ C\, = \, C_d \ \subseteq \ S\] be the intersection of $S$ with a general plane $\PP \subseteq \PP^3$. 
Since $S$ is normal, $\phi$ is defined in a neighborhood
of $C$, and it restricts to a morphism $f : C \lra X$
birational onto its image. Then  the determinant  of $d \phi \mid C$ determines a non-zero mapping
\[
f^*\OO_X(K_X) \lra \OO_C(d-4).
\]
Using the numerical hypothesis of the Proposition, this implies 
\[
\frac{b^2}{b-1} \cdot \deg f^*\OO_X(H)
\ \leq \ \deg f^*\OO_X(K_X)
\ \leq \ d(d-4) \ < \ d^2.
\]

We can therefore apply the observation at the beginning of
the proof to the composition
\[
C \overset{f}{\lra} X \hookrightarrow \PP^N. \tag{*}
\]
This gives rise to a rational mapping
\[
g : \PP \dra \PP^N
\]
defined by polynomials $P_0,\ldots,P_N$ of degree $t < d/b$, extending (*). Now the argument concludes as in the proof of Theorem \ref{ChatGPT.Thm}. Namely, for reasons of degree the pullbacks to $\PP$ of the polynomials cutting out $X$ in $\PP^N$  vanish identically, and hence $g$ maps $\PP$ to $X$. Since $K_X$ is ample, $\PP$ cannot dominate $X$ and hence $\PP$ must map to $f(C)$. But this curve is birational to $C$, whereas any curve dominated by $\PP$ is rational. This contradiction completes the proof. 
\end{proof}

\begin{remark}
John Ottem points out that one can use the idea of the previous proof to construct examples without invoking
Lemma \ref{prop:pencil}. In fact, let $D \subseteq \PP^{11}$ be a smooth complete intersection of ten quadrics.
We claim that there is no non-constant mapping
$f : C \lra D$ from a smooth plane curve $C=C_d$ of degree $d$.
To see this, set $\alpha = f^*\OO_D(1)$.  Adjunction and Riemann--Hurwitz yield
\[
8 \deg \alpha \ \leq \ d(d-3).
\]
On the other hand, taking $t$ to be the largest integer with $2t < d$, one finds that
\[
\hh{0}{C}{\OO_C(t)} \ = \ \binom{t+2}{2}
\ > \ \frac{d^2}{8} \ > \ \deg \alpha.
\]
Since $\alpha$ is effective, this gives an inclusion $\alpha \subseteq \OO_C(t)$. The argument of the
previous proof then shows that $f$ extends to a rational mapping $\PP^2 \dra D$, which is impossible.
Thus for example $D \times \PP^1$ does not admit a normal model in $\PP^3$.
\end{remark}

\begin{remark}
Via a suitable extension of Lemma \ref{prop:pencil} and the approach of \cite[Exercise 4.12]{LLS}, it seems likely that one could adapt this argument to produce examples of surfaces that do not admit models as higher codimension complete intersections with isolated singularities in a fixed projective space. However we have not carried  out the details. \end{remark}

\begin{remark}
The present note leaves open the interesting question of normal models for celebrity candidates such as K3 and abelian surfaces. Our earlier paper \cite{CLM} constructs  examples for a one-dimensional family of genus two Jacobians.
\end{remark}

 %%%%%%%%%%%%%%%%%%%%%%%%%
% REFERENCES
%%%%%%%%%%%%%%%%%%%%%%%%%

\end{document}